\documentclass[12pt]{article}
\usepackage{lineno}
\usepackage{orcidlink}
\usepackage{amsmath}     
\usepackage{amssymb}     
\usepackage{amsthm}
\usepackage{amsfonts}
\usepackage{hyperref}
\usepackage{comment}
\usepackage[font=small]{caption}
\usepackage{tikz}
\usepackage[percent]{overpic}
\usepackage[showonlyrefs]{mathtools}
\mathtoolsset{showonlyrefs}
\numberwithin{equation}{section}
\def\re{\operatorname{Re}}
\def\im{\operatorname{Im}}

\def\dist{\operatorname{dist}}
\def\dens{\operatorname{dens}}

\def\meas{\operatorname{meas}}
\def\sing{\operatorname*{sing}}

\def\ann{\operatorname*{ann}}
\def\N{\mathbb{N}}

\def\R{\mathbb{R}}
\def\C{\mathbb{C}}

\newcommand*{\defeq}{\mathrel{\vcenter{\baselineskip0.5ex \lineskiplimit0pt
                        \hbox{\scriptsize.}\hbox{\scriptsize.}}}
        =}

\newtheorem{theorem}{Theorem}[section]
\newtheorem{lemma}[theorem]{Lemma}

\theoremstyle{definition}

\theoremstyle{remark}

\newtheorem*{ack}{Acknowledgment}
\begin{document}  
\title{Entire functions of small order with escaping sets of measure zero}
\author{Walter Bergweiler\orcidlink{0000-0001-5345-1831} and
Weiwei Cui\orcidlink{0000-0003-2505-4710}\thanks{The authors acknowledge partial support by a grant from Shandong Province.
Cui was partially supported by NSFC (No.\ 12401105, No.\ 12522108)
and Shandong Provincial Natural Science Fund for Excellent Young Scientists Program
(Overseas) (No.\ 2025HWYQ-021).}}
\date{}
\maketitle
\begin{abstract}
It is shown that there exists an entire function of any preassigned positive order for
which the escaping set has measure zero.
%
%
\end{abstract}
\section{Introduction and results}\label{sec:intro}
Let $f$ be a transcendental entire function.
The \emph{Fatou set} $F(f)$ of $f$ is the set of all $z\in\C$ where the iterates $f^n$ of $f$ 
form a normal family and its complement $J(f)\defeq \C\setminus F(f)$ is the \emph{Julia set}.
The \emph{escaping set} $I(f)$ is the set of all $z$ for which $|f^n(z)|\to\infty$.
These sets play a central role in the iteration theory of transcendental entire functions;
see \cite{Bergweiler1993,Schleicher2010} for an introduction to transcendental dynamics 
and \cite{Bergweiler2025a} for a thorough discussion of the escaping set.

An entire function $f$ is said to be of \emph{finite order} if there exists $\mu\in\R$ such that
$|f(z)|\leq \exp(|z|^\mu)$ whenever $|z|$ is sufficiently large. 
The infimum of the set of all these $\mu$ is called the \emph{order of $f$} and denoted by $\rho(f)$.

The following result answers a question in \cite[Question 9.18]{Bergweiler2025a}.
Here $\meas X$ denotes the Lebesgue measure of a measurable subset $X$ of $\C$.
\begin{theorem} \label{thm1}
For each $\rho>0$ there exists an entire function $f$ of order $\rho$ with
$I(f)\subset J(f)$ and $\meas J(f)=0$. In particular, $\meas I(f)=0$.
\end{theorem}
This result is new only if $\rho<1/2$; see the first remark in Section~\ref{sec:remarks}.
For a discussion of results concerning the measure of the escaping set
we refer to~\cite[Section~9.2]{Bergweiler2025a}.

The set of singularities of the inverse $f^{-1}$ of $f$
is denoted by $\sing(f^{-1})$.
It consists of the critical and finite asymptotic values of~$f$.
The set 
\begin{equation} \label{a1}
P(f)\defeq \overline{\bigcup_{n=0}^\infty f^n(\sing(f^{-1}))}
\end{equation}
 is called the \emph{postsingular set}.

The \emph{density} $\dens(X,Y)$ of a measurable set $X$ in a measurable
set $Y$ of positive measure is defined by
\begin{equation} \label{a2}
\dens (X,Y) \defeq \frac{\meas(X\cap Y)}{\meas(Y)}.
\end{equation}
A measurable set $E$ is called \emph{thin at infinity} if there exists $R,\varepsilon>0$ such that 
\begin{equation} \label{a3}
\dens (E,D(a,r)) \leq 1-\varepsilon
\end{equation}
for all $a\in\C$ and all $r\geq R$.
Here and in the following $D(a,r)$ denotes the open disk of radius $r$ around the point~$a$.
Later we will also use the notation $\ann(r,R)\defeq \{z\colon r<|z|<R\}$ for an annulus.

Stallard~\cite[Theorem B]{Stallard1990} proved that if $f$ is a transcendental entire function which satisfies
\begin{equation} \label{a4}
\dist(P(f),J(f))>0
\end{equation}
and for which $J(f)$ is thin at infinity, then $\meas J(f)=0$.
Here and in the following $\dist(\cdot,\cdot)$ denotes the Euclidean distance.

We will make a stronger hypothesis than~\eqref{a4} but weaken the 
hypothesis that $J(f)$ is thin at infinity.
\begin{theorem} \label{thm2}
Let $f$ be a transcendental entire function. Suppose that~\eqref{a4} holds and that there 
exists $\eta\in (0,1]$ such that 
\begin{equation} \label{a5}
\dist(p,J(f))\geq \eta|p|
\end{equation}
for all $p\in P(f)$. Suppose also that there exist $K>1$ and $R_0,\varepsilon>0$ such that
\begin{equation} \label{a6}
\dens\!\left(J(f),\ann\!\left(\frac{R}{K},KR\right)\right)\leq 1-\varepsilon 
\end{equation}
for $R\geq R_0$.
Then $\meas J(f)=0$. 
\end{theorem}
Of course, one can combine~\eqref{a4} and~\eqref{a5} into one condition by requiring
that there exists $\eta>0$ such that 
\begin{equation} \label{a7}
\dist(p,J(f))\geq \eta (1+|p|)
\end{equation}
for all $p\in P(f)$.

We note that if~\eqref{a5} holds and $z\in J(f)$, then
\begin{equation} \label{a5a}
\dist(z,P(f))\geq \frac{\eta}{2}|z| .
\end{equation}
To see this suppose that there exists $p\in P(f)$ with $|z-p|<\eta|z|/2$. 
Then $|p|>(1-\eta/2)|z|\geq |z|/2$ and thus~\eqref{a5} yields that
$|z-p|\geq \eta |p| >\eta |z|/2>|z-p|$, a contradiction.

One ingredient in Stallard's proof was her result \cite[Theorem A]{Stallard1990}
 that it follows from~\eqref{a4} that 
\begin{equation} \label{a8}
|(f^n)'(z)|\to\infty
\end{equation}
as $n\to\infty$ for all $z\in J(f)$.

The corresponding result in our setting is the following.
We refer to \cite[Section 4]{Bergweiler1993} for the terminology used here.
\begin{theorem} \label{thm3}
Let $f$ be a transcendental entire function satisfying~\eqref{a4} and~\eqref{a5} for some
$\eta>0$. Then
\begin{equation} \label{a9}
\left|\frac{(f^n)'(z)}{f^n(z)}\right| \to\infty
\end{equation}
as $n\to\infty$ for all $z\in J(f)$.

If, in addition, $P(f)$ is contained in attracting basins, then $f$ has neither 
Baker domains nor bounded simply connected wandering domains.
\end{theorem}
\begin{ack}
This paper was written while the first author was visiting Shandong University.
He would like 
to thank the Research Center for Mathematics and Interdisciplinary Sciences and
the second author for the hospitality.
\end{ack}
\section{Proofs of Theorems~\ref{thm2} and~\ref{thm3}}\label{sec:proof23}
\begin{proof}[Proof of Theorem~\ref{thm3}]
Let $z\in J(f)$ and $K>0$.
We have to show that if $n$ is sufficiently large, then $|(f^n)'(z)/f^n(z)|\geq K$.

Let $\delta\defeq\eta/(8K)$. Since the Julia set is the closure of the set of repelling periodic 
points, there exists a periodic point $\xi\in D(z,\delta)$. 
Choose $R>0$ such that the orbit of $\xi$ is contained in $D(0,(1-\eta)R)$.

First we consider the case that $|f^n(z)|\geq R$.
By~\eqref{a5a}, the branch $\varphi_n$ of $(f^n)^{-1}$ that maps 
$f^n(z)$ to $z$ can be continued analytically to the disk $D(f^n(z),\eta|f^n(z)|/2)$.
By the Koebe one quarter theorem, 
\begin{equation} \label{a10}
\varphi_n\!\left( D\!\left(f^n(z),\frac{\eta}{2}|f^n(z)|\right)\right) \supset D(z,r) 
\end{equation}
where
\begin{equation} \label{a11}
r \geq \frac14 \cdot |\varphi_n'(f^n(z))| \cdot \frac{\eta}{2}|f^n(z)| 
=
\frac{\eta}{8}\cdot \left|\frac{f^n(z)}{(f^n)'(z)}\right|  .
\end{equation}
Noting that the 
orbit of $\xi$ is contained in $D(0,(1-\eta)R)$ 
and hence does not intersect $D(f^n(z),\eta|f^n(z)|/2)$, we see that
$\xi\notin \varphi_n( D(f^n(z),\eta|f^n(z)|/2))$.
We conclude that $r\leq\delta$.
Hence, as required,
\begin{equation} \label{a12}
\left|\frac{(f^n)'(z)}{f^n(z)}\right|  
\geq \frac{\eta}{8r}
\geq \frac{\eta}{8\delta}=K .
\end{equation}
This conclusion was made under the hypotheses
that $|f^n(z)|\geq R$.
But if $|f^n(z)|< R$, then~\eqref{a12} holds 
for sufficiently large $n$ by Stallard's result~\eqref{a8}.

To prove the remaining claims we assume that $P(f)$ is contained in attracting basins.
Suppose first that $f$ has a Baker domain~$U$.
By \cite[Theorem~3]{Bergweiler1995a}, there exists a sequence $(p_n)$ in $P(f)$ 
tending to $\infty$ such that $\dist(p_n,U)=o(|p_n|)$ as $n\to\infty$.
Since $\dist(p_n,J(f))\leq\dist(p_n,U)$ this contradicts~\eqref{a5}.

Suppose next that $f$ has a bounded simply connected wandering domain~$U$.
Then~\eqref{a9} holds in particular for all $z\in\partial U$.
It is not difficult to see that once it is known that~\eqref{a9} holds for all $z\in J(f)$,
then it follows that it holds uniformly on any compact subset of $J(f)$.
Thus~\eqref{a9} holds uniformly for $z\in\partial U$.

Since $P(f)$ is contained in attracting basins, the wandering domain $U$ and its forward images do not contain
critical points. By the minimum modulus principle, \eqref{a9} also holds for $z\in U$.
Moreover, $f^n$ is univalent in $U$ for all~$n\in\N$.

Let now $z\in U$ and $r>0$ such that $D(z,r)\subset U$.
By the Koebe one quarter theorem, 
\begin{equation} \label{a13}
f^n(D(z,r))\supset 
D\!\left(f^n(z),\frac{1}{4}|(f^n)'(z)| r \right) .
\end{equation}
It now follows from~\eqref{a9} that $0\in f^n(D(z,r))\subset f^n(U)$ for large $n$,
contradicting the assumption that $U$ is wandering.
\end{proof}
The following lemma is a simple consequence of the Koebe distortion theorem.
\begin{lemma} \label{la:distortion}
Let $D$ be a domain in $\C$  and let $C$ be a compact subset of~$D$.
Then there exists a positive constant $M$ such if $\varphi\colon D\to\C$ is univalent, 
then $|\varphi'(u)/\varphi'(v)|\leq M$ for all $u,v\in C$.
\end{lemma}
\begin{proof}[Proof of Theorem~\ref{thm2}]
Suppose that $\meas J(f)>0$. Let $z_0\in J(f)$ be a point of density of $J(f)$.
For $n\in\N$, put $z_n\defeq f^n(z_0)$ and write $z_n=r_n e^{i\theta_n}$.

Suppose first that $|z_n|\geq R_0$.
We consider the domain
\begin{equation} \label{d1}
W_n\defeq \left\{ re^{i\theta}\colon K^{-t_n}<\frac{r}{r_n}<K^{t_n},\ |\theta-\theta_n|<t_n\pi\right\},
\end{equation}
where $t_n\in (0,1]$ is chosen maximal with the property that $P(f)\cap W_n=\emptyset$.

First we consider the case that $t_n<1$.
This implies that there exists $p_n\in P(f)\cap\partial W_n$.
By~\eqref{a5a} we have 
\begin{equation} \label{d2a}
|z_n-p_n|\geq \frac{\eta}{2} r_n. 
\end{equation}
We will use this to obtain a lower bound for $t_n$.
In order to do so we note that any point in the closure of $W_n$ can be connected to $z_n$ by a 
path of length less than $(K^{t_n}-1)r_n+K^{t_n}r_nt_n\pi$.
By the convexity of $t\mapsto K^t-1$, we have $K^t-1\leq (K-1)t\leq Kt$ if $0<t<1$ and $K\geq 1$. 
We thus find that
the length of the above path is less than $(\pi+1) Kt_nr_n$. Thus 
\begin{equation} \label{d2b}
\overline{W_n}\subset D(z_n,(\pi+1) Kt_nr_n).
\end{equation}
Since $p_n\in \partial W_n\subset\overline{W_n}$ we see by combining \eqref{d2a} and \eqref{d2b} that 
\begin{equation} \label{d2c}
t_n\geq \frac{\eta}{(\pi+1)2 K} .
\end{equation}

For $\delta>0$ we consider the subdomain
\begin{equation} \label{d2}
W_n^\delta\defeq \left\{ re^{i\theta}\colon K^{-(1-\delta)t_n}<\frac{r}{r_n}<K^{(1-\delta)t_n},\ |\theta-\theta_n|<(1-\delta)t_n\pi\right\}.
\end{equation}
Then
\begin{equation} \label{d3a}
\begin{aligned}
\dist(\partial W_n^\delta,\partial W_n)
&= 
\left|K^{t_n}r_n e^{i(\theta_n+t_n\pi)}
-K^{(1-\delta)t_n}r_n e^{i(\theta_n+(1-\delta)t_n\pi)}\right|
\\ &
=
K^{(1-\delta)t_n}r_n
\cdot\left|  \left(K^{\delta t_n}-1\right) +\left(1- e^{-i\delta t_n\pi}\right)\right|
\\ &
\leq K r_n \cdot (K+\pi)\delta t_n .
\end{aligned}
\end{equation}
For sufficiently small $\delta$ thus
\begin{equation} \label{d3}
\dist(\partial W_n^\delta,\partial W_n)\leq \frac{\eta}{2 K}  r_n\leq \frac{\eta}{2}|p_n|.
\end{equation}

By our hypothesis~\eqref{a5},
\begin{equation} \label{d4}
D(p_n,\eta|p_n|)\subset F(f).
\end{equation}
It is not difficult to see that~\eqref{d3} and~\eqref{d4} imply the existence of a 
positive constant $\alpha$ such that 
\begin{equation} \label{d5}
\dens( F(f),W_n^\delta)\geq \alpha.
\end{equation}

Now we consider the case that $t_n=1$ so that $W_n$ is equal to the annulus $\ann(r_n/K,Kr_n)$ 
slit at one straight line.
It now follows from~\eqref{a6} that there exist $\delta>0$ and $\alpha>0$ 
such that~\eqref{d5} holds.
Thus~\eqref{d5} holds in any case.

Again, let $\varphi_n$ be the branch of the inverse of $f^n$ that maps $z_n$ to~$z_0$.
By the choice of $t_n$, this branch extends to a univalent function in $W_n$.

In order to bound the distortion of $\varphi_n$ on $W_n^\delta$ we consider the rectangles
\begin{equation} \label{d6}
Q\defeq \{w\colon |\re w|<\log K,\ |\im w|<\pi\}
\end{equation}
and
\begin{equation} \label{d7}
Q^\delta\defeq \{w\colon |\re w|<(1-\delta)\log K,\ |\im w|<(1-\delta)\pi\}.
\end{equation}
The function $h_n$ given by
\begin{equation} \label{d8}
h_n(w)\defeq z_n\exp(t_n w)
\end{equation}
maps $Q$ univalently onto $W_n$ and $Q^\delta$ onto $W_n^\delta$. 
We conclude that $g_n\defeq \varphi_n\circ h_n$ is univalent in~$Q$.
Applying Lemma~\ref{la:distortion} with $D=Q$ and $C=\overline{Q^\delta}$ we find that 
there exists a constant $M$ such that $|g_n'(u)/g_n'(v)|\leq M$ for $u,v\in Q^\delta$.
Since $|h_n'(u)/h_n'(v)|\leq K^2$ for $u,v\in Q$ we conclude that
$|\varphi_n'(u)/\varphi_n'(v)|\leq K^2 M$ for $u,v\in W_n^\delta$.

With $s_n\defeq |\varphi_n'(z_n)|=1/|(f^n)'(z_0)|$ thus 
\begin{equation} \label{d8a}
\frac{s_n}{K^2M}\leq |\varphi_n'(z)|\leq K^2 M s_n
\end{equation}
for $z\in W_n^\delta$.
Since, as noted already before~\eqref{d2b}, every point in $W_n^\delta$ can be  connected to $z_n$ by a path of length 
less than $(\pi+1)K r_n$, 
we conclude that
\begin{equation} \label{d12}
\varphi_n(W_n^\delta)\subset D(z_0,\rho_n)
\end{equation}
where
\begin{equation} \label{d13}
\rho_n
\defeq
K^2 M s_n
\cdot
(\pi+1)K r_n 
= 
(\pi+1) K^3 M \cdot r_n s_n 
\end{equation}

It follows from~\eqref{d5}, \eqref{d8a} and~\eqref{d12} that
\begin{equation} \label{d10}
\begin{aligned} 
\meas(F(f)\cap D(z_0,\rho_n))
&\geq \meas(F(f)\cap \varphi_n(W_n^\delta))
\\ &
= \meas(\varphi_n(F(f)\cap W_n^\delta))
\\ &
\geq  \frac{s_n^2}{K^4 M^2} \meas (F(f)\cap W_n^\delta )
\\ &
\geq  \frac{\alpha s_n^2}{K^4 M^2} \meas W_n^\delta .
\end{aligned} 
\end{equation}
The measure of $W_n^\delta$ can be computed explicitly. But even without
explicit computation it is easily deduced from~\eqref{d2c} that there exists
a positive constant $\beta$ such that $\meas W_n^\delta\geq \beta r_n^2$.
Thus
\begin{equation} \label{d10a}
\meas(F(f)\cap D(z_0,\rho_n))
\geq  \frac{\alpha\beta}{K^4 M^2}  r_n^2 s_n^2
=  \frac{\alpha\beta}{K^{10} M^4 (\pi+1)^2}  \rho_n^2 .
\end{equation}
This estimate was obtained under the condition that $|z_n|\geq R_0$.
Suppose that is the case for infinitely many~$n$.
Since $r_ns_n=|f^n(z_0)/(f^n)'(z_0)|\to 0$ by Theorem~\ref{thm3} and thus $\rho_n\to 0$,
the estimate~\eqref{d10a} contradicts our assumption that $z_0$ is a point of density of $J(f)$.

The case that $|z_n|< R_0$ for all but finitely many $n$ is similar.
We sketch the argument,
which is already in Stallard's paper~\cite{Stallard1990},
only briefly.
Put $r\defeq \dist(P(f),J(f))/2$.
There exists $\alpha>0$ such that 
$\dens(F(f),D(z,r))\geq \alpha$ for all $z\in D(0,R_0)$. 
In particular,
$\dens(F(f),D(z_n,r))\geq \alpha$ if $z_n\in D(0,R_0)$. 
Since $\varphi_n$ is univalent in $D(z_n,2r)$, it has bounded distortion on $D(z_n,r)$.
As before we can now conclude that $z_0$ is not a point of density of $J(f)$.
\end{proof}
\section{Proof of Theorem~\ref{thm1}}\label{sec:proof1}
\subsection{Preliminary estimates} \label{subsec:prelim}
Our function $f$ will be of the form
\begin{equation} \label{b1}
f(z)=z^2 \prod_{k=N}^\infty \left( 1-\frac{z}{x_k}\right)^{2^k} .
\end{equation}
Here $N\in\N$ and the $x_k$ are such that, for some $a>1$ and all $k\geq N$,
\begin{equation} \label{b2}
a^{k-1/2}\leq x_k \leq a^{k+1/2}
\quad\text{and}\quad \frac{x_{k+1}}{x_k}\geq a^{1/2} .
\end{equation}
Actually, for most $k$ we will have $x_k=a^k$.
In particular, we will have $x_N=a^N$.
But in order to achieve~\eqref{a5} we 
will perturb some $x_k$ to a value satisfying~\eqref{b2}.

It is not difficult to see that the infinite product in~\eqref{b1} converges if $a>2$.
But we will actually assume that both $a$ and $N$ are large.

We begin with some general results concerning functions of the form~\eqref{b1}.
First we note that it follows from~\eqref{b2} that if $n, m\geq N$, then
\begin{equation} \label{b3}
a^{n-m-1}\leq \frac{x_{n}}{x_m}\leq a^{n-m+1}.
\end{equation}

As usual, let
\begin{equation} \label{c1}
M(r,f)\defeq \max_{z=r} |f(z)|
\end{equation}
denote the maximum modulus.
\begin{lemma} \label{la4}
If $a$ and $N$ are sufficiently large, then
\begin{equation} \label{c2}
\log M(x_n,f)\leq 2^n (4\log a+3)
\end{equation}
for all $n\geq N$.
\end{lemma}
\begin{proof}
We have 
\begin{equation} \label{c3}
\log M(x_n,f) 
\leq 2\log x_n + \sum_{k=N}^\infty 2^k\log\!\left( 1+\frac{x_n}{x_k}\right) 
=2\log x_n+ S_1+S_2+S_3,
\end{equation}
where $S_1$ is the sum over the range $N\leq k\leq n-1$ and $S_3$ is the sum over
all $k\geq n+1$, while $S_2$ is the term corresponding to $k=n$.
For $n=N$ we have $S_1=0$.

For $n>N$ we deduce from~\eqref{b3} that
\begin{equation} \label{c4}
\begin{aligned}
S_1
&\leq \sum_{k=N}^{n-1} 2^k \log\!\left(\frac{2x_n}{x_k}\right)
\leq 
\sum_{k=N}^{n-1} 2^k \log 2 +
\sum_{k=N}^{n-1} 2^k (n-k+1)\log a 
\\ &
\leq 
2^n \log 2 + 2^{n+1}\log a 
\sum_{k=-\infty}^{n-1} 2^{k-n-1} (n-k+1)
\\ &
= 
2^n \log 2 + 2^{n+1}\log a 
\sum_{j=2}^\infty \frac{j}{2^{j}} 
=  2^n (3\log a +\log 2) .
\end{aligned}
\end{equation}
For large $a$ it also follows from \eqref{b2} and \eqref{b3} that
\begin{equation} \label{c5a}
\sum_{k=n+1}^\infty 2^{k} \frac{x_n}{x_k}
\leq 
\frac{2^{n+1}}{a^{1/2}} + \sum_{k=n+2}^\infty \frac{2^{k}}{a^{k-n-1}}
=\frac{2^{n+1}}{a^{1/2}} + \frac{2^{n+2}}{a-2} \leq \frac{4}{a^{1/2}} \cdot 2^n 
\end{equation}
and hence that
\begin{equation} \label{c5}
S_3
\leq \sum_{k=n+1}^\infty 2^{k} \frac{x_n}{x_k} 
\leq 2^n .
\end{equation}
Since 
\begin{equation} \label{c5b}
S_2=2^n\log 2
\end{equation}
 and $2\log x_n\leq (2n+1)\log a \leq 2^n\log a$ if $N$ and hence $n$ are large,
the conclusion follows.
\end{proof}

\begin{lemma} \label{la5}
If $a$ and $N$ are sufficiently large, then
\begin{equation} \label{c10}
\min_{|z|=a^{1/4}x_n} \log |f(z)|\geq
\log M(x_n,f) + 2^n\cdot \frac16 \log a 
\end{equation}
for all $n\geq N$.
\end{lemma}
\begin{proof}
Let $|z|=a^{1/4}x_n$. Then
\begin{equation} \label{c6}
\begin{aligned} 
\log|f(z)|
&\geq
2\log\!\left( a^{1/4}x_n\right)
+\sum_{k=N}^\infty 2^k\log\!\left| 1-\frac{z}{x_k}\right| 
\\ &
=
2\log\!\left( a^{1/4}x_n\right)
+S_1'+S_2'+S_3',
\end{aligned} 
\end{equation}
where, as before, $S_1'$ is the sum over the range $N\leq k\leq n-1$ and $S_3'$ is the sum over
all $k\geq n+1$, while $S_2'$ is the term corresponding to $k=n$.
For $n=N$ we again have $S_1'=0$.

We want to compare the terms in the sums in~\eqref{c3} and~\eqref{c6}.
We clearly have $2\log\!\left( a^{1/4}x_n\right)\geq 2\log x_n$ and 
for $N\leq k\leq n-1$ and $|z|=a^{1/4}x_n$ we also have 
\begin{equation} \label{c7}
\log\!\left| 1-\frac{z}{x_k}\right| 
\geq \log\!\left| \frac{a^{1/4}x_n}{x_k}-1\right| 
\geq \log\!\left| \frac{2x_n}{x_k}\right| 
\geq \log\!\left|1+ \frac{x_n}{x_k}\right| 
\end{equation}
if $a$ is large.
This yields that
\begin{equation} \label{c8}
S_1'\geq S_1.
\end{equation}
Next, 
\begin{equation} \label{c9}
S_2'
\geq 2^n\log\!\left| a^{1/4}-1\right| \geq 
2^n\cdot \frac15 \log a
\end{equation}
if $a$ is large.
Finally, noting that $\log(1-t)\geq -2t$ for $0\leq t\leq 1/2$,
we deduce from~\eqref{c5a} that
\begin{equation} \label{c11}
\begin{aligned} 
S_3'
&\geq \sum_{k=n+1}^\infty 2^k \log\!\left(1-\frac{a^{1/4}x_n}{x_k}\right)
\\ &
\geq -2 a^{1/4} \sum_{k=n+1}^\infty 2^{k} \frac{x_n}{x_k}
\geq -\frac{8}{a^{-1/4}}\cdot 2^n \geq -2^n 
\end{aligned} 
\end{equation}
for large~$a$.
Combining \eqref{c5}, \eqref{c5b}, \eqref{c8}, \eqref{c9} and \eqref{c11} yields that
\begin{equation} \label{c12}
\begin{aligned}
\min_{|z|=a^{1/4}x_n} |f(z)|- \log M(x_n,f)
&\geq S_1'-S_1+S_2'-S_2+S_3'-S_3
\\ &
\geq 2^n\left( \frac15 \log a -3\right)
\geq 2^n\cdot \frac16 \log a 
\end{aligned} 
\end{equation}
for large~$a$.
\end{proof}
\begin{lemma} \label{la6}
If $a$ and $N$ are sufficiently large, then
\begin{equation} \label{c18}
\log\log M(r,f)=\frac{\log 2}{\log a} \log r +O(1)
\end{equation}
as $r\to\infty$. In particular, $f$ has order $\log 2/\log a$.
\end{lemma}
\begin{proof}
For $r>x_{N}$ we choose $n$ such that $x_{n-1}\leq r<x_n$.
By~\eqref{b2} this implies that $a^{n-3/2}\leq r<a^{n+1/2}$.
Thus $\log r=n\log a +O(1)$.
Together with Lemma~\ref{la4} we obtain
\begin{equation} \label{c19}
\log \log M(r,f)\leq n\log 2 +O(1)
= \frac{\log 2}{\log a} \log r +O(1) .
\end{equation}
For the opposite direction we choose $n$ with
$a^{1/4}x_{n}\leq r<a^{1/4}x_{n+1}$.
Again we have $\log r=n\log a +O(1)$.
Since $\log \log M(r,f)\geq n\log 2 -O(1)$ 
by Lemma~\ref{la5} this yields the conclusion.
\end{proof}

We put $x_{N-1}\defeq 0$ so that the zeros of $f$ are given by the sequence $(x_k)_{k\geq N-1}$.
Each interval $(x_k,x_{k+1})$ contains a critical point $c_k$ of~$f$.
In fact, each such interval contains only one critical point and $f$
has no further critical points besides its zeros.
This follows since $f$ is a limit of real polynomials with only real zeros and thus belongs 
to the so-called Laguerre--P\'olya class of entire functions;
see also~\cite[Chapter~6, Theorem~5.1]{Goldberg2008}.

It follows from Lemma~\ref{la5} that if $n\geq N$, then
\begin{equation} \label{b6}
f(c_{n}) \geq f\!\left(a^{1/4}x_n\right)
\geq a^{2^n/6} M(x_n,f) 
\geq a^{2^n/6} f(c_{n-1}) .
\end{equation}
The following lemma estimates $c_n$ and $f(c_n)$ if $n=N-1$.
\begin{lemma} \label{la1}
If $a$ and $N$ are sufficiently large, and $x_N=a^N$, then
\begin{equation} \label{b4}
c_{N-1}\leq 2 \left(\frac{a}{2}\right)^{N}
\end{equation}
and
\begin{equation} \label{b5}
f(c_{N-1})\geq a^{3N/2+1}.
\end{equation}
\end{lemma}
\begin{proof}
For $0=x_{N-1}<x<x_N$ we have
\begin{equation} \label{b7}
\frac{f'(x)}{f(x)}
= \frac{2}{x}+\sum_{k=N}^\infty \frac{2^k}{x-x_k}
\leq \frac{2}{x}-\sum_{k=N}^\infty \frac{2^k}{x_k}
\leq \frac{2}{x}-\frac{2^N}{x_N}
= \frac{2}{x}- \left(\frac{2}{a}\right)^{N} .
\end{equation}
It follows that $f'(2(a/2)^N)\leq 0$. This yields~\eqref{b4}.

To prove~\eqref{b5} we note that
\begin{equation} \label{b8}
f(c_{N-1})\geq f\!\left(\frac{x_N}{2^N}\right)
=\left(\frac{x_N}{2^N}\right)^2
\cdot 
\left(1-\frac{1}{2^N}\right)^{2^N}
\cdot 
\prod_{k=N+1}^\infty \!\left(1-\frac{x_N}{2^Nx_k}\right)^{2^k}.
\end{equation}
Since $(x_N/2^N)^2=a^{2N}/2^{2N}$,
\begin{equation} \label{b10}
\left(1-\frac{1}{2^N}\right)^{2^N} \geq \frac14
\end{equation}
and, by~\eqref{c5a},
\begin{equation} \label{b11}
\begin{aligned} 
\log \prod_{k=N+1}^\infty \!\left(1-\frac{x_N}{2^Nx_k}\right)^{2^k}
& = \sum_{k=N+1}^\infty 2^k\log\!\left(1-\frac{x_N}{2^Nx_k}\right)
\\ &
\geq - \frac{2}{2^N}\sum_{k=N+1}^\infty 2^{k}\frac{x_N}{x_k}
\geq -\frac{8}{a^{1/2}}\geq -1 ,
\end{aligned} 
\end{equation}
we deduce from~\eqref{b8} that
\begin{equation} \label{b12}
f(c_{N-1})\geq 
\frac{a^{2N}}{2^{2N}}
\cdot
\frac{1}{4e}
\geq 
a^{3N/2+ 1}
\end{equation}
if $a$ is large.
\end{proof}
\begin{lemma} \label{la2}
If $a$ and $N$ are sufficiently large, then $f(D(0,1/2))\subset D(0,1/3)$.
\end{lemma} 
\begin{proof}
For $|z|\leq 1/2$ we have 
\begin{equation} \label{b20}
\begin{aligned}
\log|f(z)| 
&\leq \log\!\left(|z|^2\right)
+ \sum_{k=N}^\infty 2^{k}\log\!\left(1+\frac{|z|}{x_k}\right)
\\ &
\leq \log\!\frac14 
+ \sum_{k=N}^\infty 2^{k}\frac{|z|}{x_k}
\leq \log\!\frac14 
+ \sum_{k=N}^\infty \frac{2^{k-1}}{a^{k-1/2}}
\\ &
= \log\!\frac14
+\frac{a^{3/2}}{a-2} 
\left(\frac{2}{a}\right)^{N-1}
<\log \frac13
\end{aligned}
\end{equation}
if $a$ and $N$ are large enough.
\end{proof}
\begin{lemma} \label{la3}
Let $\gamma\defeq 1/a^5$. 
If $a$ and $N$ are sufficiently large, then
\begin{equation} \label{b21}
f(D(x_n,\gamma x_n))\subset D\!\left(0,\frac13\right)
\end{equation}
for all $n\geq N$.
\end{lemma} 
\begin{proof}
Let $z\in D(x_n,\gamma x_n)$. Then $|z|\leq 2 x_n$ and
\begin{equation} \label{c13}
\begin{aligned}
\log|f(z)|
&\leq
2\log (2x_n)
+\sum_{k=N}^\infty 2^k\log\!\left| 1-\frac{z}{x_k}\right|
\\ &
=
2\log (2x_n)
+S_1''+S_2''+S_3'',
\end{aligned} 
\end{equation}
where, as before, the $S_j''$ split the sum into the sum over
the range $N\leq k\leq n-1$, the term with $k=n$ and the sum over all $k\geq n+1$.
Very similar to~\eqref{c4} we have
\begin{equation} \label{c14}
S_1''
\leq \sum_{k=N}^{n-1} 2^k \log\!\left(1+\frac{2x_n}{x_k}\right)
\leq \sum_{k=N}^{n-1} 2^k \log\!\left(\frac{3x_n}{x_k}\right)
\leq  2^n (3\log a +\log 3) 
\end{equation}
and by~\eqref{c5a} we have
\begin{equation} \label{c15}
S_3''
\leq \sum_{k=n+1}^\infty 2^k \log\!\left(1+\frac{2x_n}{x_k}\right)
\leq 2 \sum_{k=n+1}^\infty 2^{k} \frac{x_n}{x_k}
\leq \frac{8}{a^{1/2}}\cdot 2^n
\leq 2^{n}
\end{equation}
for large~$a$.
Moreover, 
$2\log (2x_n)\leq 2\log 2+(2n+1)\log a\leq 2^n\log a$ if $N$ and hence $n$ are large.

Since
\begin{equation} \label{b25}
S_2'' =2^n\log\frac{|x_n-z|}{x_n}\leq 2^n\log\gamma
\end{equation}
the above estimates yield that 
\begin{equation} \label{c16}
\log|f(z)|\leq 2^n ( 4\log a +\log 3 +\log \gamma +1)
=2^n ( -\log a +\log 3 +1)<\log \frac13
\end{equation}
if $a$ and $N$ are sufficiently large.
\end{proof}

\subsection{Construction of a function} \label{subsec:construction}
We will define a sequence $(f_n)_{n\geq N-1}$ of functions of the form
given by~\eqref{b1} and~\eqref{b2} by recursion.
The function $f$ will be the limit of this sequence.

The zeros and critical points of $f_n$ will be denoted by a superscript $n$; that is,
for $n\geq N-1$ we put $w_{N-1}^n\defeq 0$, denote by $w_k^n$ the zero of $f_n$ in the 
interval $[a^{k-1/2},a^{k+1/2})$ and by $c_k^n$ the critical point in $(w_k^n,w_{k+1}^n)$.

The function $f_{N-1}$ is defined by putting $w_{k}^{N-1}\defeq a^k$ for $k\geq N$.
The idea is now as follows. We want to achieve that the critical value
$f(c_n)$ is close to a zero of $f$ for
all $n\geq N-1$. In order to do so we define $f_{n+1}$ in such a way that $f_n(c_n^n)$ is a 
zero of $f_{n+1}$ and in fact also a zero of~$f$.
The convergence of the sequence $(f_n)$ will be sufficiently fast 
to ensure that $f(c_n)$ is close to this zero of~$f$.

To define $f_N$ we note that by~\eqref{b5} there exists
\begin{equation} \label{b28a}
m_{N-1}\geq 
\frac32 N+1+\frac12
= \frac32 (N+1) 
\end{equation}
such that 
\begin{equation} \label{b28}
a^{m_{N-1}-1/2} \leq f_{N-1}\!\left(c_{N-1}^{N-1}\right) <a^{m_{N-1}+1/2} .
\end{equation}
We define $f_N$ by choosing
\begin{equation} \label{b29}
x_k^N=
\begin{cases}
x_k^{N-1} & \text{if } k \neq m_{N-1} , \\
f_{N-1}\!\left(c_{N-1}^{N-1}\right) & \text{if } k = m_{N-1} .
\end{cases}
\end{equation}
Note that $m_{N-1}>N$ so that $x_N^N=x_N^{N-1}=a^N$.

Since $f_N$ and $f_{N-1}$ differ only in the choice of one zero, 
\begin{equation} \label{b30}
\log\left|\frac{f_N(z)}{f_{N-1}(z)}\right| 
=2^{m_{N-1}} 
\left( 
\log\left|1-\frac{z}{x_{m_{N-1}}^{N}}\right|
-\log\left|1-\frac{z}{x_{m_{N-1}}^{N-1}}\right|
\right)
\end{equation}
We want to estimate this expression for small $|z|$. More specifically, we will
obtain an upper bound for it if $|z|\leq a(a/2)^N$. By~\eqref{b4} this includes the cases
where $z=c_{N-1}^{N-1}$ and $z=c_{N-1}^{N}$.

In order to do so we note that 
$2m_{N-1}/3 \geq N+1\geq N+1/2$
by~\eqref{b28a}.
We deduce that if $|z|\leq 2(a/2)^N$, then
\begin{equation} \label{b31}
\left| \frac{z}{x_{m_{N-1}}^{N}}\right|
\leq 
\frac{2\left(\frac{a}{2}\right)^N}{a^{m_{N-1}-1/2}}
=
\frac{1}{2^{N-1} a^{m_{N-1}-N-1/2}}
\leq 
\frac{1}{2^{N-1} a^{m_{N-1}/3}} .
\end{equation}
The same estimate holds with $x_{m_{N-1}}^{N}$ replaced by $x_{m_{N-1}}^{N-1}$.
Together with the estimate $|\log(1-w)|\leq 2|w|$ for $|w|\leq 1/2$ we deduce from~\eqref{b30}
that if $|z|\leq 2(a/2)^N$, then
\begin{equation} \label{b32}
\left|\log\left|\frac{f_N(z)}{f_{N-1}(z)}\right| \right|
\leq 2^{m_{N-1}} \cdot \frac{4}{2^{N-1} a^{m_{N-1}/3}}
=
\frac{8}{2^N}\cdot  \left(\frac{2}{a^{1/3}}\right)^{m_{N-1}}
\end{equation}
for large $a$ and~$N$. 
Together with~\eqref{b4} this implies that
\begin{equation} \label{b33}
f_{N}\!\left(c_{N-1}^{N}\right)
\leq 2 f_{N-1}\!\left(c_{N-1}^{N}\right)
\leq 2 f_{N-1}\!\left(c_{N-1}^{N-1}\right)
\end{equation}
and analogously
\begin{equation} \label{b34}
 f_{N-1}\!\left(c_{N-1}^{N-1}\right)
\leq 2 f_{N}\!\left(c_{N-1}^{N}\right) 
\end{equation}
for large $a$ and~$N$. 
Together with the definition of $m_{N-1}$ in~\eqref{b28} the last two inequalities yield that 
\begin{equation} \label{b35}
a^{m_{N-1}-1} \leq f_{N}\!\left(c_{N-1}^{N}\right) <a^{m_{N-1}+1} ,
\end{equation}
provided $a$ and $N$ are large.

Suppose now that $n\geq N$ and that $f_n$ and $m_{n-1}$ have been defined with
\begin{equation} \label{b36}
a^{m_{n-1}-1} \leq f_{n}\!\left(c_{n-1}^{n}\right) <a^{m_{n-1}+1} .
\end{equation}
Choose $m_n$ such that 
\begin{equation} \label{b37}
a^{m_{n}-1/2} \leq f_{n}\!\left(c_{n}^{n}\right) <a^{m_{n}+1/2} .
\end{equation}
Using~\eqref{b6} we see that 
\begin{equation} \label{b38}
a^{m_{n}+1/2} \geq f_{n}\!\left(c_{n}^{n}\right) \geq
a^{2^n/6} f_{n}\!\left(c_{n-1}^{n}\right) \geq
a^{2^n/6} a^{m_{n-1}-1} 
\end{equation}
and thus
\begin{equation} \label{b39}
m_n\geq \frac16 2^n +m_{n-1}-\frac32 \geq \frac17 2^n +m_{n-1}
\end{equation}
if $N$ and hence $n$ are large.
So the sequence $(m_n)$ increases rapidly.

We now define $f_{n+1}$ by choosing
\begin{equation} \label{b40}
x_k^{n+1}=
\begin{cases}
x_k^{n} & \text{if } k \neq m_{n} , \\
f_{n}\!\left(c_{n}^{n}\right) & \text{if } k = m_{n} .
\end{cases}
\end{equation}
Then 
\begin{equation} \label{b41}
\log\left|\frac{f_{n+1}(z)}{f_{n}(z)}\right|
=2^{m_{n}} 
\left(  
\log\left|1-\frac{z}{x_{m_{n}}^{n+1}}\right| 
-\log\left|1-\frac{z}{x_{m_{n}}^{n}}\right|
\right) .
\end{equation}
Similarly as before we want to estimate this expression in particular for 
$z=c_n^n$ and $z=c_n^{n+1}$.
Since $c_n^n< w_{n+1}^n$ and $c_n^{n+1}< w_{n+1}^{n+1}$,
both points are less than $a^{n+3/2}$. 
For $|z|\leq a^{n+3/2}$ we have 
\begin{equation} \label{b42}
\left| \frac{z}{x_{m_{n}}^{n}}\right|
\leq \frac{a^{n+3/2}}{a^{m_{n}-1/2}}
= \frac{1}{a^{m_{n}-n-2}}
\leq \frac{1}{a^{m_{n}/2}} 
\end{equation}
if $N$ and hence $n$ and $m_n$ are large.
Again the same estimate holds with $x_{m_{n}}^{n}$ replaced by $x_{m_{n}}^{n+1}$.
Similarly as before for the case $n=N-1$ we deduce from these inequalities that 
if $|z|\leq a^{n+3/2}$, then
\begin{equation} \label{b43}
\left|\log\left|\frac{f_{n+1}(z)}{f_{n}(z)}\right|\right|
\leq 2^{m_{n}} \cdot \frac{4}{a^{m_{n}/2}}
=4\left(  \frac{2}{a^{1/2}}\right)^{m_n} .
\end{equation}
As before this implies also that 
\begin{equation} \label{b44}
a^{m_{n}-1} \leq f_{n+1}\!\left(c_{n}^{n+1}\right) <a^{m_{n}+1} ,
\end{equation}
completing the inductive step.

In particular it follows from~\eqref{b43} that the infinite product 
\begin{equation} \label{b45}
\prod_{k=N}^\infty \frac{f_k(z)}{f_{k-1}(z)}
\end{equation}
converges. Thus the limit 
\begin{equation} \label{b46}
f(z)\defeq \lim_{k\to\infty} f_k(z) =f_{N-1}(z)
\prod_{k=N}^\infty \frac{f_k(z)}{f_{k-1}(z)}
\end{equation}
exists. 

\subsection{The postsingular set of the function constructed} \label{subsec:postsingular}
First we note that the zeros $w_k^{N-1}=a^k$ of $f_{N-1}$ have been changed in 
the construction only if $k$ has the form $k=m_n$ for some $n\geq N-1$.
Thus $w_k=a^k$ if $k$ does not have this form, while 
$w_{m_n}=w_{m_n}^{n+1}=f_n(c_n^n)$ for $n\geq N-1$.

We want to show that $f$ satisfies the hypotheses of Theorem~\ref{thm2}.
In order to do so we note first that 
Lemma~\ref{la5} implies that $f$ does not have asymptotic values.
The critical points of $f$ are given by the zeros and the sequence $(c_n)_{n\geq N-1}$.
The critical values are thus given by $0$ and the sequence $(f(c_n))_{n\geq N-1}$.

Noting that $c_n<a^{n+3/2}$ we deduce from~ \eqref{b39} and ~\eqref{b43} that if $n\geq N$, then
\begin{equation} \label{b48}
\begin{aligned} 
\log\left|\frac{f(c_n)}{x_{m_n}}\right|
&=
\log\left|\frac{f(c_n)}{f_n(c_n^n)}\right|
\leq
\log\left|\frac{f(c_n)}{f_n(c_n)}\right|
=\sum_{k=n}^\infty
\log\left|\frac{f_{k+1}(c_n)}{f_k(c_n)}\right|
\\ &
\leq 
4 \sum_{k=n}^\infty \left(\frac{2}{a^{1/2}}\right)^{m_k}
\leq 
4 \sum_{k=n}^\infty \left(\frac{2}{a^{1/2}}\right)^{2^k/7}
\leq
\frac{1}{a^6} .
\end{aligned} 
\end{equation}
if $a$ and $N$ and hence $n$ are large.
Analogously, 
\begin{equation} \label{b49}
\log\left|\frac{f(c_n)}{x_{m_n}}\right|
\geq
\log\left|\frac{f(c_n^n)}{f_n(c_n^n)}\right|
\geq -\frac{1}{a^6} .
\end{equation}
The last two estimates yield that 
\begin{equation} \label{b50}
\left|\frac{f(c_n)}{x_{m_n}}-1\right|\leq
\frac{1}{2a^5} =\frac{\gamma}{2}
\end{equation}
and hence that
\begin{equation} \label{b51}
f(c_n)\in D\!\left(x_{m_n},\frac{\gamma}{2} x_{m_n}\right) 
\end{equation}
for $n\geq N$.

For $n=N-1$ this follows similarly. Here we find using also~\eqref{b32} besides~\eqref{b43}
that
\begin{equation} \label{b52}
\left|\log\left|\frac{f(c_{N-1})}{x_{m_{N-1}}}\right|\right|
\leq \frac{8}{2^N}\cdot  \left(\frac{2}{a^{1/3}}\right)^{m_{N-1}}
+ 4 \cdot\sum_{k=N}^\infty \left(\frac{2}{a^{1/2}}\right)^{2^k/7}
\leq \frac{1}{a^6} 
\end{equation}
if $a$ and $N$ are large.
As above we deduce that~\eqref{b51} also holds for $n=N-1$.

Since $D(x_n,\gamma x_n))\subset F(f)$ by Lemmas~\ref{la2} and~\ref{la3}, 
we conclude that $\dist(f(c_n),J(f))\geq \gamma x_n/2$. 
It also yields that
$f(c_n)\leq (1+\gamma/2)x_n\leq 3x_n/2$ so that we obtain
$\dist(f(c_n),J(f))\geq \gamma f(c_n)/3$.

We conclude that~\eqref{a5} is satisfied for $p=f(c_n)$ with $\eta\defeq\gamma/3$. 
In fact,  Lemmas~\ref{la2} and~\ref{la3}
now yield that~\eqref{a4} is also satisfied and 
that~\eqref{a5} is satisfied for all 
$p\in P(f)$ for this value of $\eta$,
provided that $a$ is large so that $\eta=1/(3a^5)$ is small.

\subsection{Completion of the proof of Theorem~\ref{thm1}} \label{subsec:completion}
It was shown in Section~\ref{subsec:postsingular} that the function $f$ 
constructed in Section~\ref{subsec:construction} satisfies
the hypotheses of Theorems~\ref{thm2} and~\ref{thm3}. 
Theorem~\ref{thm2} yields that $\meas J(f)=0$.

We now show that $I(f)\subset J(f)$.
This follows if we show that $f$ has neither Baker domains nor wandering domains. 
In order to do so we note that 
we have seen in Section~\ref{subsec:postsingular} not only that~\eqref{a4} and~\eqref{a5} hold,
but also that $P(f)$ is in the attracting basin of~$0$.
Theorem~\ref{thm3} thus yields that $f$ has neither 
Baker domains nor bounded simply connected wandering domains.

Concerning unbounded simply connected wandering domains,
we note that $\rho(f)=\log 2/\log a$ by Lemma~\ref{la6}.
Thus $\rho(f)<1/2$ if $a>4$ (and we have assumed throughout that $a$ is large).
There is a conjecture of Baker~\cite{Baker1981} saying that entire functions
of order less than $1/2$ do not have such domains.
While this conjecture is still open, there are various partial results which 
apply to the function we have constructed.
For example, it was proved by Anderson and Hinkkanen (see~\cite[Theorem~2]{Anderson1998} 
and \cite[p.~205]{hinkkanen-survey})
as well as  Wang~\cite{Wang2001} that Baker's conjecture holds
for functions of positive lower order.
Nicks, Rippon and Stallard~\cite{Nicks2018realzeros} proved this
conjecture for functions with real zeros.
Either of these results yields that our function $f$ does not have simply connected wandering domains.

We note that the proofs in~\cite{Anderson1998} and~\cite{Wang2001} are based on minimum 
modulus estimates. Using the techniques applied there one could also deduce the boundedness 
of simply connected wandering domains directly from Lemma~\ref{la5}.

Suppose now that $f$ has a multiply connected wandering domain~$U$.
A result of Zheng~\cite{Zheng2006} says that then there exist
sequences $(r_n)$ and $(R_n)$ tending to infinity such that 
$R_n/r_n\to\infty$ as $n\to\infty$
and $\ann(r_n,R_n)\subset f^n(U)$ for large~$n$.
This is a contradiction since for $r>a^N$ every annulus $\ann(r,R)$ with $R>a^2r$ contains 
a zero of~$f$.
We conclude that $f$ has no wandering domains at all. 
Since, as already mentioned, $f$ also does not have Baker domains, we deduce that
$I(f)\subset J(f)$.

We remark that the conclusion $R_n/r_n\to\infty$ in Zheng's result may be strengthened
to $R_n\geq r_n^{1+\varepsilon}$ for some $\varepsilon>0$ and all large~$n$, but we 
do not need this result \cite[Theorem~1.2]{Bergweiler2013}.

It remains to prove that we can achieve any preassigned order.
Recall here that $\rho(f)=\log 2/\log a$ by Lemma~\ref{la6}.
However, since we have assumed throughout that $a$ is large, say $a\geq a_0$,
we have achieved so far only $\rho(f)=\rho$ for any given $\rho \in (0,\log 2/\log a_0]$.

To deal with larger values of $\rho$ we note that we also required that
$N$ is large, say $N\geq N_0$.
But we may take $N\geq N_0$ as large as we want.
We modify the function $f$ given by~\eqref{b1} by considering
\begin{equation} \label{b1a}
g(z)\defeq z^2 \prod_{k=N}^\infty \left( 1-\frac{z^{2^N}}{x_k}\right)^{2^{k-N}} .
\end{equation}
Then 
\begin{equation} \label{b53}
f\!\left(z^{2^N}\right) = g(z)^{2^N}.
\end{equation}
Hence 
\begin{equation} \label{b54}
f^n\!\left(z^{2^N}\right) = g^n(z)^{2^N}
\end{equation}
for all $n\in\N$. We conclude that $z\in I(g)$ if and only if $z^{2^N}\in I(f)$.
Also, $z\in J(g)$ if and only if $z^{2^N}\in J(f)$.
Since $I(f)\subset J(f)$ and $\meas J(f)=0$ we deduce that 
$I(g)\subset J(g)$ and $\meas J(g)=0$. In particular, $\meas I(g)=0$.

It is not difficult to see that $\rho(g)=2^N \rho(f)$. We conclude that 
there are examples of order $\rho$
satisfying the conclusion of Theorem~\ref{thm1} not only for
$\rho \in (0,2/\log a_0]$, 
but for any $\rho>0$.

This completes the proof of Theorem~\ref{thm1}.

\section{Remarks}\label{sec:remarks}
1.
As already mentioned, examples with the properties given in
Theorem~\ref{thm1} are known already for $\rho\geq 1/2$.
For $\rho>1/2$ such examples are easily obtained
from results by Eremenko and Lyubich~\cite[Theorems~7 and~8]{Eremenko1992}.
In fact, 
put $f(z)\defeq \lambda E_{1/\rho}(z)$,
where $E_{1/\rho}$ is the Mittag-Leffler function
and $\lambda\in\C\setminus\{0\}$.
Then $\rho(f)=\rho$ and for $\rho>1/2$ also $\meas I(f)=0$ and $I(f) \subset J(f)$.
Moreover, if $\lambda>0$ is sufficiently small, then $\meas J(f)=0$;
 cf.~\cite[Section~4]{Aspenberg2012}.
Examples of order $1/2$ for which the Julia set and the
escaping set have measure zero were constructed in~\cite{Cui2020}.

2. The escaping set of the function constructed in the proof of Theorem~\ref{thm1}
has Hausdorff dimension~$2$. This follows from a result in~\cite{Bergweiler2010a}
where it is shown the Hausdorff dimension of the intersection of Julia set and escaping
set of an entire function $f$ is equal to $2$
if there exist $A,B,C,r_0>1$ such that
\begin{equation}\label{regular}
A\log M(r,f)\leq \log M(Cr,f)\leq B\log M(r,f)
\end{equation}
for $r\geq r_0$.
It is not difficult to deduce from Lemma~\ref{la6} that this condition is 
satisfied for our function~$f$.

3.
It follows from a result of Rippon and Stallard~\cite[p.~790 and p.~814]{Rippon2012}
that the escaping set of the function constructed in the proof of Theorem~\ref{thm1}, 
 is a spider's web; see also \cite[Corollaries 7.31 and 7.38]{Bergweiler2025a}.
Sixsmith~\cite{Sixsmith2015a} considered a class of 
entire functions for which the escaping set is a spider's web of positive measure.
In contrast, for our example the escaping set is a spider's web of measure zero.
We are not aware of previous examples of such spiders' webs.


\noindent
Walter Bergweiler\\
Mathematisches Seminar\\
Christian-Albrechts-Universit\"at zu Kiel\\
Heinrich-Hecht-Platz 6\\
24098 Kiel\\
Germany\\
{\tt Email: bergweiler@math.uni-kiel.de}

\medskip

\noindent
Weiwei Cui\\
Research Center for Mathematics and Interdisciplinary Sciences\\
Shandong University\\
Qingdao, 266237\\
China\\
{\tt Email: weiwei.cui@sdu.edu.cn }
\end{document}